\documentclass[11pt]{article}
\usepackage{amsmath,amssymb,amsfonts,amscd}
\usepackage{mathrsfs}
\IfFileExists{dsfont.sty}{\usepackage{dsfont}}{}
\usepackage{graphicx}
\usepackage{epsfig,psfrag,eepic}
\usepackage{pifont}
\usepackage{enumitem}
\usepackage{latexsym}
\usepackage{color,colordvi}
\usepackage{cite}

\newtheorem{theorem}{Theorem}[section]

\newtheorem{lemma}{Lemma}[section]

\newtheorem{conjecture}{Conjecture}[section]

\def\qed{\hfill \ensuremath{\square}}

\def\pf{\noindent {\it Proof. }}

\usepackage[colorlinks=true,linkcolor=blue,citecolor=blue,urlcolor=blue]{hyperref}
\usepackage[mathlines]{lineno}
\begin{document}
	
	\title{The optimal binding function for $(P_5,W_4)$-free graphs}

	\author{Di Wu$^{1}$\footnote{Email: 1975335772@qq.com; diwu@njit.edu.cn}\\
		\small $^1$Department of Mathematics and Physics\\
		\small Nanjing Institute of Technology, Nanjing 211167, Jiangsu, China\\
	}
	\date{}
	\maketitle
	\begin{abstract}
	We use $P_k$ and $C_k$ to denote a {\em path} and a {\em cycle} on $k$ vertices, respectively. For two vertex-disjoint graphs $H$ and $F$, let $H + F$ denote their {\em join}. The {\em 4-wheel} is the graph $W_4=K_1+C_4$. Let $G$ be a $(P_5,W_4)$-free graph. Char and Karthick proved that $\chi(G)\le\frac{3}{2}\omega(G)$ [Discrete Math. 345 (2022) 112795] and conjectured that $\chi(G)\le\lceil\frac{10\omega(G)}{7}\rceil$ [Discrete Appl. Math. 364 (2025) 99--119]. In this paper, we show that for every integer $k\ge1$, the largest possible value of $\chi(G)$ when $\omega(G)=k$ is $\lfloor\frac{3k}{2}\rfloor$.
	For $k\ge2$, the complement of the Andr\'asfai graph on $3k-1$ vertices attains this bound.
	When $k=14$, this graph needs 21 colors, disproving the conjectured bound of 20.
		
	\begin{flushleft}
\end{flushleft}

	\end{abstract}

	\section{Introduction}\label{introduction}
	
	Throughout this paper, all graphs are finite and simple. We follow \cite{BM08} for undefined notation and terminology. As usual, $P_k$ and $C_k$ denote the path and the cycle on $k$ vertices, respectively. We say that a graph $G$ {\em contains} a graph $H$ if $H$ is isomorphic to an induced subgraph of $G$. A graph $G$ is {\em $H$-free} if it does not contain $H$. More generally, for a family $\mathcal{H}$ of graphs, $G$ is $\mathcal{H}$-free if it contains no member of $\mathcal{H}$ as an induced subgraph. 
	
	Let $G$ and $H$ be two vertex-disjoint graphs. The {\em union} $G\cup H$ is the graph with $V(G\cup H)=V(G)\cup V(H)$ and $E(G\cup H)=E(G)\cup E(H)$. The {\em join} $G+H$ is the graph with $V(G+H)=V(G)\cup V(H)$ and $E(G+H)=E(G)\cup E(H)\cup\{xy\;|\; x\in V(G), y\in V(H)\}$.
	
	A {\em clique} (resp. {\em stable set}) of a graph $G$ is a set of pairwise adjacent (resp. pairwise nonadjacent) vertices. The {\em clique number} $\omega(G)$ and the {\em stability number} $\alpha(G)$ are the maximum sizes of a clique and a stable set in $G$, respectively. For distinct vertices $u,v\in V(G)$, we write $u\sim v$ if $uv\in E(G)$ and $u\not\sim v$ otherwise. 

	For an integer $k\ge0$, let $[k]=\{1,\ldots,k\}$. A $k$-{\em coloring} of $G$ is a mapping $c: V(G)\to [k]$ such that $c(u)\neq c(v)$ whenever $u\sim v$ in $G$. The {\em chromatic number} $\chi(G)$ of $G$ is the minimum integer $k$ such that $G$ admits a $k$-coloring. A family $\mathcal G$ of graphs is $\chi$-{\em bounded} if there is a function $f$ such that $\chi(H)\le f(\omega(H))$ for every induced subgraph $H$ of every graph in $\mathcal G$. Such a function is called a {\em binding function} for $\mathcal G$; see Gy\'arf\'as~\cite{Gy87}.

\begin{figure}[htbp]
    	\begin{center}
    		\includegraphics[width=11cm]{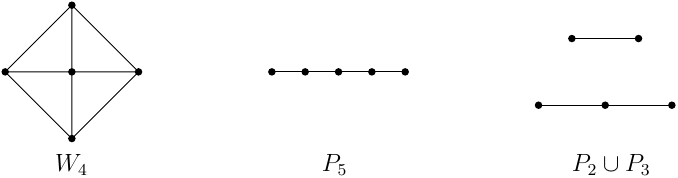}
    	\end{center}
    	\vskip -20pt
    	\caption{The graphs $W_4$, $P_5$ and $P_2\cup P_3$.}
    	\label{fig-0}
    \end{figure}

    The {\em 4-wheel} is the graph $W_4=K_1+C_4$. Choudum, Karthick and Shalu~\cite{CKS07} proved that every $(P_5,C_4)$-free graph $G$ satisfies $\chi(G)\le\lceil\frac{5\omega(G)}{4}\rceil$.
    Karthick and Maffray~\cite{KM19} showed that the same bound holds when $P_5$ is replaced by $P_6$.
    Since $W_4$ contains an induced $C_4$, every $(P_5,C_4)$-free graph is $(P_5,W_4)$-free.
    For this larger class, Choudum, Karthick and Shalu~\cite{CKS07} obtained the bound $\chi(G)\le5\lceil\frac{5\omega(G)}{4}\rceil$.
    Wu, Li and Li~\cite{WLL25} considered $W_4$-free graphs with $P_2\cup P_3$ forbidden in place of $P_5$ and proved that every such graph $G$ satisfies $\chi(G)\le2\omega(G)$. (See Figure \ref{fig-0} for $W_4$, $P_5$ and $P_2\cup P_3$.)
    
   Char and Karthick \cite{CK22} improved the upper bound for $(P_5,W_4)$-free graphs as follows. 
   
    \begin{theorem}[{\normalfont\cite{CK22}}]\label{thm:orig}
   		Every $(P_5,W_4)$-free graph $G$ satisfies $\chi(G)\le \frac{3}{2}\omega(G)$.
   \end{theorem}
   
   One case of their proof concerns {\em quasi-line graphs}, that is, graphs in which the neighborhood of every vertex is the union of two cliques. For this case they applied a theorem of Chudnovsky and Ovetsky~\cite{CO07}, who proved the same upper bound for quasi-line graphs.

   For a lower bound, Char and Karthick~\cite{CK22} used a graph on 20 vertices from the work of Choudum, Karthick and Shalu~\cite{CKS08}. For each positive integer $t$, they replaced each vertex by a clique of size $t$, with all edges between two cliques if the original vertices were adjacent and none otherwise. The resulting graph is $(P_5,W_4)$-free, has clique number $7t$, and has no stable set of size 3. Its $20t$ vertices therefore need at least $10t$ colors. Char and Karthick~\cite[Conjecture~2]{CK25} later proposed the following conjecture.

    \begin{conjecture}[{\normalfont\cite[Conjecture~2]{CK25}}]\label{conj}
	Every $(P_5,W_4)$-free graph $G$ satisfies $\chi(G)\le \left\lceil\frac{10\omega(G)}{7}\right\rceil$.

     \end{conjecture}

    The cycle $C_5$ has clique number 2 and chromatic number 3, so it attains the upper bound $\chi(G)\le\frac{3}{2}\omega(G)$. Conjecture~\ref{conj} gives the same bound for $C_5$, since $\lceil\frac{20}{7}\rceil=3$.

    For each integer $k\ge2$, let $G_k$ be the complement of the Andr\'asfai graph on $3k-1$ vertices~\cite{And62}. The first graph in this family, $G_2$, is isomorphic to $C_5$. For even $k$, Chudnovsky and Ovetsky~\cite{CO07} used $G_k$ to show that their bound for quasi-line graphs is tight. We use this family to determine the optimal binding function for $(P_5,W_4)$-free graphs.

    \begin{theorem}\label{thm:main}
	For every integer $k\ge1$, the maximum chromatic number of a $(P_5,W_4)$-free graph with clique number $k$ is $\lfloor\frac{3k}{2}\rfloor$.
	Moreover, this maximum is attained by a graph with no stable set of size 3.
    \end{theorem}

    The graph $G_{14}$ has 41 vertices, clique number 14 and chromatic number 21, whereas Conjecture~\ref{conj} gives an upper bound of 20. In fact, 14 is the smallest clique number for which the conjecture fails. If $0\le k\le13$, then $\frac{3k}{2}-\frac{10k}{7}=\frac{k}{14}<1$, and hence $\lfloor\frac{3k}{2}\rfloor\le\lceil\frac{10k}{7}\rceil$. More generally, for every positive integer $t$, the graph $G_{14t}$ needs $21t$ colors, while the conjectured bound is $20t$.

    In Section~\ref{sec:extremal}, we study the graphs $G_k$ in detail and use them to prove Theorem~\ref{thm:main}.

	\section{Proof of Theorem \ref*{thm:main}}\label{sec:extremal}
	
	For vertices $u,v$ of a connected graph $G$, their {\em distance} $d_G(u,v)$ is the minimum number of edges in a path from $u$ to $v$ in $G$. 
	
\begin{figure}[htbp]
		\begin{center}
			\includegraphics[width=12cm]{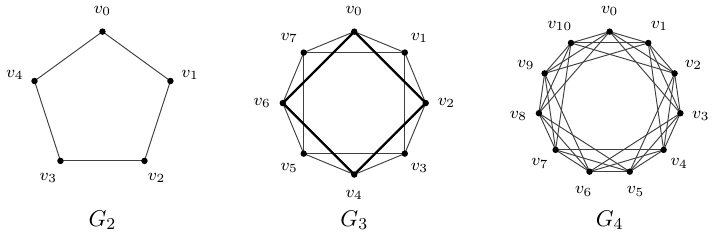}
		\end{center}
		\vskip -25pt
		\caption{The graphs $G_2$, $G_3$ and $G_4$.}
		\label{fig-1}
	\end{figure}

	Let $k\ge2$ be an integer, let $n=3k-1$, and let $C=v_0v_1\cdots v_{n-1}v_0$ be a cycle, with subscripts taken modulo $n$. Let $G_k$ be the graph with $V(G_k)=V(C)$ and $E(G_k)=\{uv : u,v\in V(C),\ 1\le d_C(u,v)\le k-1\}$. Its complement is the Andr\'asfai graph on $3k-1$ vertices; see Andr\'asfai~\cite{And62} and the description in~\cite[Section~1.1]{BMRS19}. Each vertex has $k-1$ neighbors in each direction on $C$, so $G_k$ is $(2k-2)$-regular and has $(3k-1)(k-1)$ edges. In particular, $G_{14}$ is 26-regular and has 533 edges. The first three graphs are shown in Figure~\ref{fig-1}.
	
	Let $v\in V(G)$. We use $N_G(v)$ to denote the set of vertices adjacent to $v$ and let $N_G[v]=N_G(v)\cup\{v\}$. If it does not cause any confusion, we usually omit the subscript $G$ and simply write $N(v)$ and $N[v]$. 
	
	In $G_3$, $\{v_0,v_2,v_4,v_6\}$ induces a $C_4$. We first show that no induced $C_4$ in $G_k$ can be contained in the neighborhood of a vertex. 
	
	\begin{lemma}\label{lem:local}
		For every $k\ge2$, the graph $G_k$ is $W_4$-free and $\omega(G_k)=k$.
	\end{lemma}
	
	\pf A vertex is the center of an induced $W_4$ if and only if its neighborhood contains an induced $C_4$. By the rotational symmetry of $G_k$, it suffices to show that $G_k[N(v_0)]$ is $C_4$-free. By the definition of $G_k$, $N(v_0)=\{v_1,\ldots,v_{k-1},v_{n-k+1},\ldots,v_{n-1}\}$. For convenience, we write $v_{-i}$ for $v_{n-i}$ when $1\le i\le k-1$. Then the vertices of $N[v_0]$ appear consecutively on $C$ in the order $v_{-k+1},\ldots,v_{-1},v_0,v_1,\ldots,v_{k-1}$. 
	
	For integers $a,b$ with $-k+1\le a<b\le k-1$, the two paths on $C$ from $v_a$ to $v_b$ have lengths $b-a$ and $n-(b-a)$. Since $b-a\le2k-2$, it follows that $n-(b-a)\ge k+1$. Hence
	\begin{equation}\label{eq:local}
		\mbox{for $-k+1\le a<b\le k-1$, $v_a\sim v_b$ if and only if  $b-a\le k-1$.}
	\end{equation}
	
	Suppose that 4 vertices in $N(v_0)$ induce a $C_4$. Let $v_a$ have the smallest subscript among the 4 vertices in the above ordering, and let $v_b$ and $v_c$ be
	its two neighbors on the $C_4$, where $b<c$. By~(\ref{eq:local}), $a<b<c\le a+k-1$. It follows that $c-b\le k-2$, and hence $v_b\sim v_c$ by~(\ref{eq:local}). This
	is a chord of the $C_4$, a contradiction. Thus $G_k$ is $W_4$-free.
	
	By~(\ref{eq:local}), $\{v_0,v_1,\ldots,v_{k-1}\}$ is a clique, so $\omega(G_k)\ge k$. For the reverse inequality, let $Q$ be a maximum clique. By symmetry we may assume that $v_0\in Q$, and so
	$Q\subseteq N[v_0]$. Let $a$ and $b$ be the smallest and largest subscripts of vertices in $Q$ in the above ordering. Since $v_a\sim v_b$, we have $b-a\le k-1$
	by~(\ref{eq:local}). Hence $|Q|\le b-a+1\le k$. This proves Lemma~\ref{lem:local}. \qed
		
	\medskip
	
	In the notation of Camp\^elo et al.~\cite{CCMS13}, $G_k$ is the antiweb $\overline{W_k^{3k-1}}$. Their Theorem~2 also gives the value of $\chi(G_k)$ below. We give a direct proof.

	\begin{lemma}\label{lem:colors}
		For every $k\ge2$, $\alpha(G_k)=2$ and $\chi(G_k)=\lfloor\frac{3k}{2}\rfloor$.
	\end{lemma}
	
	\pf Since $v_0\not\sim v_k$, we have $\alpha(G_k)\ge2$. Suppose that $v_a,v_b,v_c$ are pairwise nonadjacent, where $0\le a<b<c<n$. Then each of $b-a$, $c-b$ and
	$n-c+a$ is at least $k$. Adding these inequalities gives $n\ge3k$, contrary to $n=3k-1$. Therefore $\alpha(G_k)=2$, and each color class has at most 2 vertices.
	
	Let $h=\lfloor\frac{n}{2}\rfloor$. For $0\le i<h$, $d_C(v_i, v_{i+h})=h\ge k$, so we may assign them the same color. Use a different
	color for each of these $h$ pairs. If $n$ is odd, only $v_{n-1}$ remains, and we give it one further color. This gives a coloring with $\lceil\frac{n}{2}\rceil$
	colors. Since a color class has size at most 2, fewer colors do not suffice. Thus $\chi(G_k)=\lceil\frac{3k-1}{2}\rceil=\lfloor\frac{3k}{2}\rfloor$. \qed
	
	\medskip
	
	\textbf{Proof of Theorem~\ref{thm:main}.}
	Let $G$ be a $(P_5,W_4)$-free graph with $\omega(G)=k$. By Theorem~\ref{thm:orig}, $\chi(G)\le\lfloor\frac{3k}{2}\rfloor$. For $k=1$, equality
	holds for the graph with one vertex. Suppose that $k\ge2$. Since $P_5$ contains a stable set of size 3, Lemma~\ref{lem:colors} implies that $G_k$ is $P_5$-free. By
	Lemma~\ref{lem:local}, $G_k$ is also $W_4$-free and has clique number $k$. Now Lemma~\ref{lem:colors} gives the required equality. This completes the proof of Theorem~\ref{thm:main}. \qed
	
  \section{Remarks}
	Let $3K_1$ denote the graph on 3 vertices with no edges. Choudum, Karthick and Shalu~\cite{CKS08} proved that every $(3K_1,W_4)$-free graph $G$ satisfies $\chi(G)\le2\omega(G)$. Since $P_5$ contains an induced $3K_1$, every such graph is $(P_5,W_4)$-free. The examples used in the proof of Theorem~\ref{thm:main} are also $3K_1$-free. Thus, for every $k\ge1$, the maximum chromatic number of a $(3K_1,W_4)$-free graph with clique number $k$ is $\lfloor\frac{3k}{2}\rfloor$.
	
	The graph $G_{14}$ is a counterexample to Conjecture~\ref{conj}, but every proper induced subgraph of $G_{14}$ satisfies the conjecture. Indeed, after deleting $v_{40}$, the remaining vertices can be partitioned into the 20 stable sets $\{v_i,v_{i+20}\}$, $0\le i\le19$. By symmetry, $G_{14}-v$ is 20-colorable for every vertex $v$. Hence every proper induced subgraph $H$ of $G_{14}$ satisfies $\chi(H)\le20$. If $\omega(H)=14$, this is exactly the conjectured bound. If $\omega(H)\le13$, the conjecture holds by the observation following Theorem~\ref{thm:main}.

	{	\section*{Declarations}
		\begin{itemize}[nosep,leftmargin=*]
			\item \noindent{\bf Acknowledgements} This work was supported by the National Natural Science Foundation of China (NSFC) under Grant No. 12601670 and the Scientific Research Foundation of Nanjing Institute of Technology, China (No. YKJ202448).
			\item \textbf{Conflict of interest}\quad The author declares no conflict of interest.
			\item \textbf{Data availability statement}\quad This manuscript has no associated data.
	\end{itemize}}

\end{document}